\documentclass[11pt,a4paper]{article}
\usepackage[a4paper,margin=1in]{geometry}
\usepackage[T1]{fontenc}
\usepackage{lmodern}
\usepackage{microtype}
\usepackage{amsmath,amssymb,amsthm,mathtools}
\usepackage{cite}
\usepackage{hyperref}
\hypersetup{hidelinks}
\newtheorem{theorem}{Theorem}[section]
\newtheorem{lemma}[theorem]{Lemma}
\newtheorem{corollary}[theorem]{Corollary}
\theoremstyle{definition}
\newtheorem{example}[theorem]{Example}
\theoremstyle{remark}
\newtheorem{remark}[theorem]{Remark}
\newcommand{\B}{\mathcal B}
\newcommand{\Gcal}{\mathcal G}
\newcommand{\Pcal}{\mathcal P_{c,C}}
\newcommand{\ip}[2]{\langle #1,#2\rangle}
\newcommand{\norm}[1]{\left\|#1\right\|}
\newcommand{\zeroop}{\mathbf{O}}

\title{Fuzzy Numerical Radii}
\author{%
Wasim Audeh$^{1}$\\[-2pt]
{\small \href{https://orcid.org/0000-0003-4603-4188}{ORCID: 0000-0003-4603-4188}}
\and
Hamid Reza Moradi$^{2,*}$\\[-2pt]
{\small \href{https://orcid.org/0000-0002-0233-0455}{ORCID: 0000-0002-0233-0455}}
\and
Mona Moradi$^{3}$\\[-2pt]
{\small \href{https://orcid.org/0000-0003-4434-2099}{ORCID: 0000-0003-4434-2099}}
}
\date{}
\begin{document}
\maketitle
\begin{center}
{\small
$^{1}$Department of Mathematics, University of Petra,
Amman, Jordan\\
E-mail address: \texttt{waudeh@uop.edu.jo}\\[2pt]
$^{2}$Department of Mathematics, Mashhad Branch,
Islamic Azad University, Mashhad, Iran\\
E-mail addresses: \texttt{hrmoradi.68@gmail.com};
\texttt{hrmoradi@mshdiau.ac.ir}\\[2pt]
$^{3}$Department of Computer Engineering, University of Torbat Heydarieh,
Torbat Heydarieh, Iran\\
E-mail address: \texttt{m.moradi0@torbath.ac.ir}\\[2pt]
Corresponding author: Hamid Reza Moradi}
\end{center}

\begin{abstract}
We define fuzzy numerical-radius and Crawford-number functions by assigning
membership levels to a family of uniformly positive metrics on a complex
Hilbert space. We prove that their positive-level cuts are compact intervals.
We also obtain an explicit Lipschitz estimate for changes in the metric.
Unitary similarities transfer classical numerical-radius and block-operator
inequalities to each metric. In finite dimensions, angular grids and metric
nets yield explicit endpoint bounds in terms of computable error terms.
\end{abstract}



\section{Introduction}
Let $\mathcal H\neq\{0\}$ be a complex Hilbert space with inner
product $\ip{\cdot}{\cdot}$, linear in the first variable.
Let $\B(\mathcal H)$ denote the algebra of all bounded linear
operators on $\mathcal H$, and let $I$ be the identity operator.
We use $\norm{x}$ for the induced vector norm and $\norm{T}$ for
the usual operator norm. For $T\in\B(\mathcal H)$, write
\[\Re T=\frac{T+T^*}{2},\qquad \Im T=\frac{T-T^*}{2i},\qquad |T|=(T^*T)^{1/2}.\]
The numerical radius and the Crawford number of $T$ are
\[
w(T)=\sup_{\norm{x}=1}|\ip{Tx}{x}|,
\qquad
m(T)=\inf_{\norm{x}=1}|\ip{Tx}{x}|.
\]
Here $m(T)$ is the Crawford number; see Frakis and Kittaneh~\cite{FrakisKittaneh2024}.

Fix $0<c\leq C<\infty$ and set
\[
\Pcal=\{G\in\B(\mathcal H):G=G^*,\ cI\leq G\leq CI\}.
\]
Following the membership-function approach to fuzzy sets
introduced by Zadeh~\cite{Zadeh1965}, let
$\mu:\Pcal\to[0,1]$ be a normal upper semicontinuous
membership function. We assume that each positive-level set
\[
\Gcal_\alpha=\{G\in\Pcal:\mu(G)\geq\alpha\},
\qquad 0<\alpha\leq1,
\]
is nonempty, compact, and convex in the operator norm.
Normality means that $\mu(G_0)=1$ for some $G_0\in\Pcal$.
These assumptions describe the fuzzy family of metrics used
throughout the paper.

\begin{remark}\label{compact-cuts}
The norm-compactness of the positive-level cuts is an additional
hypothesis. It does not follow from the definition of $\Pcal$ when
$\mathcal H$ is infinite-dimensional and $c<C$. Indeed, let
$(e_n)_{n\geq1}$ be an orthonormal sequence and let $P_n$ be the
orthogonal projection onto $\operatorname{span}\{e_n\}$. Then
\[
G_n=cI+(C-c)P_n\in\Pcal,
\qquad
\norm{G_n-G_m}=C-c\quad(n\ne m).
\]
The sequence $(G_n)$ has no norm-convergent subsequence. Thus,
$\Pcal$ is not norm-compact in this case.

The compact-cut assumption is compatible with infinite-dimensional
spaces. Suppose first that $c<C$. Take $\mathcal H=\ell^2$ and let
$K$ be the positive compact operator defined by $Ke_n=n^{-1}e_n$.
Then $0\leq K\leq I$ and $\norm{K}=1$. Put
\[
G_s=cI+s(C-c)K\quad(0\leq s\leq1),
\qquad
\mathcal S=\{G_s:0\leq s\leq1\}.
\]
We have $cI\leq G_s\leq CI$ and
$\norm{G_s-G_t}=(C-c)|s-t|$. Thus, $\mathcal S$ is compact and
convex in the operator norm. Define $\mu(G_s)=1-s$ on
$\mathcal S$ and $\mu(G)=0$ for $G\notin\mathcal S$.
This function is normal. It is also upper semicontinuous.
Indeed, if $X_n\to X\notin\mathcal S$, then $X_n\notin\mathcal S$
eventually, since $\mathcal S$ is closed. Therefore,
$\mu(X_n)=0$ eventually. If $X=G_s\in\mathcal S$, then for
terms with $X_n\in\mathcal S$ we can write $X_n=G_{s_n}$ with
$s_n\to s$. For all other terms, $\mu(X_n)=0$. Hence,
\[
\limsup_{n\to\infty}\mu(X_n)\leq1-s=\mu(G_s).
\]
Moreover,
\[
\Gcal_\alpha=\{G_s:0\leq s\leq1-\alpha\},
\qquad 0<\alpha\leq1.
\]
Thus, the positive-level cuts are nonempty, compact, and convex.
If $c=C$, then $\Pcal=\{cI\}$, and the membership function
$\mu(cI)=1$ has the same properties.
\end{remark}

For $G\in\Pcal$, define
\[
\ip{x}{y}_G=\ip{Gx}{y},
\qquad
\norm{x}_G=\ip{x}{x}_G^{1/2}.
\]
This is the ordinary $G$-weighted inner product induced by the positive
operator $G$; it is not, for a fixed $G$, a fuzzy-valued inner product.
The fuzziness in this paper lies in the membership function assigned to the
family of admissible metric operators $G$. Since
\[
\sqrt c\,\norm{x}\leq\norm{x}_G\leq\sqrt C\,\norm{x},
\]
the two norms are equivalent. Hence,
$\mathcal H_G=(\mathcal H,\ip{\cdot}{\cdot}_G)$ is a Hilbert space.
For a linear operator $T$ on this vector space, write
\[
\norm{T}_G=\sup_{\norm{x}_G=1}\norm{Tx}_G
\]
when this supremum is finite. We now show that every
$T\in\B(\mathcal H)$ is bounded on $\mathcal H_G$. For every
$x\in\mathcal H$, we have
\[
\begin{aligned}
\norm{Tx}_G^2
&=\ip{GTx}{Tx}\\
&\leq C\norm{Tx}^2 && (G\leq CI)\\
&\leq C\norm{T}^2\norm{x}^2
&& (\text{by the definition of }\norm{T})\\
&\leq \frac Cc\norm{T}^2\norm{x}_G^2
&& (cI\leq G).
\end{aligned}
\]
Taking the supremum over $\norm{x}_G=1$ gives
\[
\norm{T}_G\leq\sqrt{\frac Cc}\,\norm{T}.
\]
Conversely, if $T\in\B(\mathcal H_G)$, then
\[
\begin{aligned}
\norm{Tx}
&\leq c^{-1/2}\norm{Tx}_G && (cI\leq G)\\
&\leq c^{-1/2}\norm{T}_G\norm{x}_G
&& (\text{by the definition of }\norm{T}_G)\\
&\leq\sqrt{\frac Cc}\,\norm{T}_G\norm{x}
&& (G\leq CI).
\end{aligned}
\]
Thus, $\B(\mathcal H)=\B(\mathcal H_G)$ as sets, and the two
operator norms are equivalent.
Since $G\geq cI$, the operator $G$ is boundedly invertible.
Therefore, the adjoint of $T$ with respect to $\ip{\cdot}{\cdot}_G$
exists and is given by
\[
T^{\sharp_G}=G^{-1}T^*G.
\]
Indeed, for all $x,y\in\mathcal H$,
\[
\begin{aligned}
\ip{Tx}{y}_G
&=\ip{GTx}{y}
=\ip{Tx}{Gy}
=\ip{x}{T^*Gy}\\
&=\ip{Gx}{G^{-1}T^*Gy}
=\ip{x}{G^{-1}T^*Gy}_G.
\end{aligned}
\]
The invertibility of $G$ is essential here. If $G$ is only positive
semidefinite, the induced form may be degenerate, and an adjoint need
not exist for every bounded operator.
For a positive operator $T$ on $\mathcal H_G$, the notation
$T^{1/2}$ denotes its positive square root in $\mathcal H_G$.
We put
\[
|T|_G=(T^{\sharp_G}T)^{1/2},
\qquad
|T^{\sharp_G}|_G=(TT^{\sharp_G})^{1/2}.
\]
The $G$-numerical radius and the $G$-Crawford number of $T$ are
\[
w_G(T)=\sup_{\norm{x}_G=1}|\ip{Tx}{x}_G|,
\qquad
m_G(T)=\inf_{\norm{x}_G=1}|\ip{Tx}{x}_G|.
\]

Define $U_G:\mathcal H_G\to \mathcal H$ by $U_Gx=G^{1/2}x$ and put
\[
T_G=G^{1/2}TG^{-1/2}.
\]
For all $x,y\in\mathcal H$,
\[
\langle U_Gx,U_Gy\rangle
=\langle G^{1/2}x,G^{1/2}y\rangle
=\langle Gx,y\rangle
=\langle x,y\rangle_G.
\]
Since $G^{1/2}$ is invertible, $U_G$ is onto. Thus, $U_G$ is
unitary, and $T_G=U_GTU_G^{-1}$. Hence,
\begin{equation}\label{unitary-transfer}
w_G(T)=w(T_G),\qquad m_G(T)=m(T_G),\qquad
\norm{T}_G=\norm{T_G}.
\end{equation}

For $T\in\B(\mathcal H)$, we introduce the fuzzy numerical-radius
and fuzzy Crawford-number membership functions by
\[
\mu_{\widetilde w(T)}(r)
=\sup\{\mu(G):w_G(T)=r\},\qquad
\mu_{\widetilde m(T)}(r)
=\sup\{\mu(G):m_G(T)=r\},
\]
where the supremum of the empty set is zero. For a membership
function $\nu:\mathbb R\to[0,1]$, its positive-level cut at level $\alpha$
is
\[
[\nu]_\alpha=\{r\in\mathbb R:\nu(r)\geq\alpha\}.
\]
We write $[\widetilde w(T)]_\alpha$ and
$[\widetilde m(T)]_\alpha$ for these cuts, and set
\[
\ell_\alpha(T)=\inf_{G\in\Gcal_\alpha}w_G(T),
\qquad
u_\alpha(T)=\sup_{G\in\Gcal_\alpha}w_G(T).
\]

A membership function $\nu:\mathbb R\to[0,1]$ is a fuzzy number
if it is normal, upper semicontinuous, and fuzzy-convex, and if its
support
\[
\operatorname{supp}\nu=\overline{\{r\in\mathbb R:\nu(r)>0\}}
\]
is compact. Here, normality means that $\nu(r_0)=1$ for some
$r_0\in\mathbb R$. Fuzzy-convexity means that
\[
\nu(\lambda r+(1-\lambda)s)\geq\min\{\nu(r),\nu(s)\}
\]
for all $r,s\in\mathbb R$ and $0\leq\lambda\leq1$.
Equivalently, every positive-level cut is an interval.

Two formulations of fuzzy inner products appeared in 1991: one by
Biswas~\cite{Biswas1991} and another by El-Abyad and
El-Hamouly~\cite{ElAbyadElHamouly1991}. Hasankhani, Nazari, and
Saheli~\cite{HasankhaniNazariSaheli2010} later studied fuzzy inner
products, fuzzy Hilbert spaces, and bounded operators. Iranmanesh and
Soleimany~\cite{IranmaneshSoleimany2016} introduced a fuzzy numerical
range for operators on fuzzy Hilbert spaces. Saheli and Khajepour
Gelousalar~\cite{SaheliKhajepourGelousalar2016} described fuzzy inner
products in terms of families of crisp inner products.
For each fixed $G$, the form $\ip{x}{y}_G=\ip{Gx}{y}$ is the
$A$-induced form from semi-Hilbertian operator theory with $A=G$.
The condition $G\geq cI$ makes this form positive definite.
Faghih-Ahmadi and Gorjizadeh~\cite{FaghihAhmadiGorjizadeh2016}
studied the associated $A$-numerical radius for $A$-normal operators.
Moslehian, Xu, and Zamani~\cite{MoslehianXuZamani2020} considered
$A$-Crawford numbers, and Zamani~\cite{Zamani2019} established
further $A$-numerical-radius inequalities.
Our construction uses a different setup. For each $G$, the form
$\ip{\cdot}{\cdot}_G$ is an ordinary Hilbert-space inner product.
The fuzzy membership is placed on the family of uniformly positive
metric operators. We compute the numerical radius and the Crawford
number in each metric. Thus, we do not introduce a new definition of
fuzzy inner product. We define fuzzy-valued numerical-radius and
Crawford-number quantities generated by a fuzzy family of positive metrics.

We recall two classical estimates that will be transferred to
this setting. Abu-Omar and Kittaneh~\cite[Theorem 2.4,
Eq.~(2.3)]{AbuOmarKittaneh2015} proved
\begin{equation}\label{classical-AOK}
\frac12\sqrt{\norm{|T|^2+|T^*|^2}+2m(T^2)}
\leq w(T)\leq
\frac12\sqrt{\norm{|T|^2+|T^*|^2}+2w(T^2)}.
\end{equation}

For $G\in\Pcal$, define
\[
L_G(T)=\frac12\sqrt{
\norm{|T|_G^2+|T^{\sharp_G}|_G^2}_G+2m_G(T^2)},
\qquad
R_G(T)=\frac12\sqrt{
\norm{|T|_G^2+|T^{\sharp_G}|_G^2}_G+2w_G(T^2)}.
\]
For $0<\alpha\leq1$, put
\[
L_\alpha(T)=\inf_{G\in\Gcal_\alpha}L_G(T),
\qquad
R_\alpha(T)=\sup_{G\in\Gcal_\alpha}R_G(T).
\]
Kittaneh~\cite[Eqs.~(8)--(9)]{Kittaneh2003} also proved
\begin{equation}\label{classical-Kittaneh}
w(T)\leq\frac12\norm{|T|+|T^*|}
\leq\frac12\left(\norm{T}+\norm{T^2}^{1/2}\right).
\end{equation}

For block operators, define
\[
\widehat G=\begin{pmatrix}G&\zeroop\\\zeroop&G\end{pmatrix}
\quad\text{on }\mathcal H\oplus \mathcal H.
\]
The corresponding inner product is
\[
\ip{(x_1,x_2)}{(y_1,y_2)}_{\widehat G}
=\ip{x_1}{y_1}_G+\ip{x_2}{y_2}_G.
\]
We denote the numerical radius for this direct-sum metric by
$w_{\widehat G}$. For $\mathcal T\in\B(\mathcal H\oplus \mathcal H)$, define
\[
\mu_{\widetilde w_2(\mathcal T)}(r)
=\sup\{\mu(G):w_{\widehat G}(\mathcal T)=r\},
\]
with the supremum of the empty set equal to zero, and let
\[
[\widetilde w_2(\mathcal T)]_\alpha
=\{r:\mu_{\widetilde w_2(\mathcal T)}(r)\geq\alpha\}.
\]
Hirzallah, Kittaneh, and Shebrawi~\cite[Lemma~2.1,
Theorem~3.7]{HirzallahKittanehShebrawi2011} established
identities and two-sided estimates for numerical radii of
$2\times2$ operator matrices. Audeh, Moradi, and Sababheh obtained numerical-radius estimates
from matrix H\"older inequalities~\cite{AudehMoradiSababheh2024}.
They also studied singular-value bounds for commutators
~\cite{AudehMoradiSababhehComm2025}, operator matrices
~\cite{AudehMoradiSababheh2025}, operator forms
~\cite{AudehMoradiSababheh2026}, and weighted H\"older inequalities
~\cite{AudehMoradiSababheh2026b}. A 2026 preprint by Audeh,
Kittaneh, and Moradi gives integral representations and sharp
numerical-radius inequalities for operators and block matrices
~\cite{AudehKittanehMoradi2026}.
For $T_1,T_2,T_3,T_4\in\B(\mathcal H)$, put
$\mathcal T=\begin{pmatrix}T_1&T_2\\T_3&T_4\end{pmatrix}$,
$a=\max\{w(T_1),w(T_4)\}$, and
$b_+=w(T_2+T_3)$, $b_-=w(T_2-T_3)$.
Theorem 3.7 of Hirzallah, Kittaneh, and Shebrawi gives
\begin{equation}\label{classical-block}
\max\left\{a,\frac{b_+}{2},\frac{b_-}{2}\right\}
\leq w(\mathcal T)\leq a+\frac{b_++b_-}{2}.
\end{equation}

For $G\in\Pcal$ and
$\mathcal T=\begin{pmatrix}T_1&T_2\\T_3&T_4\end{pmatrix}$,
put
\[
a_G(\mathcal T)=\max\left\{w_G(T_1),w_G(T_4),
\frac{w_G(T_2+T_3)}2,\frac{w_G(T_2-T_3)}2\right\}
\]
and
\[
b_G(\mathcal T)=\max\{w_G(T_1),w_G(T_4)\}
+\frac{w_G(T_2+T_3)+w_G(T_2-T_3)}2.
\]
Theorem~\ref{block-main} extends this estimate to each positive metric.

When $\mathcal H=\mathbb C^n$, write
\[
H_T(\theta)=\Re(e^{i\theta}T),
\qquad T\in M_n(\mathbb C),\quad\theta\in\mathbb R,
\]
and let
$\lambda_{\max}(A)$ denote the largest eigenvalue
of a Hermitian matrix $A$. Since $T_G\in M_n(\mathbb C)$
whenever $T\in M_n(\mathbb C)$ and $G\in\Pcal$,
this notation also applies to $H_{T_G}(\theta)$. For $N\geq1$, set
\[
w_N(T)=\max_{0\leq k<N}
\lambda_{\max}\left(H_T\left(\frac{2\pi k}{N}\right)\right).
\]
A finite set $\mathcal N_\alpha\subseteq\Gcal_\alpha$ is a
$\delta$-net if every $G\in\Gcal_\alpha$ has some
$G_j\in\mathcal N_\alpha$ such that
$\norm{G-G_j}\leq\delta$.

The main new results are a Lipschitz estimate for the metric
similarity $T_G$, an exact interval formula for the fuzzy cuts,
metric transfers of classical numerical-radius inequalities,
and finite-dimensional endpoint enclosures obtained from angular
grids and metric nets. The cited crisp inequalities
remain classical; we do not claim new crisp versions of them.

\section{Main results}
\subsection{Continuity and fuzzy cuts}

The next lemma gives an explicit bound for changes in the
metric. It also proves continuity of the induced numerical
radii and operator norms.
\begin{lemma}\label{continuity}
Let $T\in\B(\mathcal H)$ and $G,K\in\Pcal$. Then the following
properties hold:
\begin{itemize}
\item[(i)]
\[
\norm{T_G-T_K}
\leq\Lambda_{c,C}\norm{T}\norm{G-K},
\qquad
\Lambda_{c,C}=\frac1{2c}+\frac{\sqrt C}{2c^{3/2}}.
\]
\item[(ii)]
\[
|w_G(T)-w_K(T)|
\leq\Lambda_{c,C}\norm{T}\norm{G-K}.
\]
\item[(iii)]
\[
|m_G(T)-m_K(T)|
\leq\Lambda_{c,C}\norm{T}\norm{G-K}.
\]
\item[(iv)] The map $G\mapsto\norm{T}_G$ is continuous.
\end{itemize}
\end{lemma}
\begin{proof}
We first prove (i), the estimate for the metric similarities.
Put $\Delta=G^{1/2}-K^{1/2}$. Then
\[
G^{1/2}\Delta+\Delta K^{1/2}=G-K.
\]
Therefore,
\[
-\frac{d}{dt}
\left(e^{-tG^{1/2}}\Delta e^{-tK^{1/2}}\right)
=e^{-tG^{1/2}}(G-K)e^{-tK^{1/2}}.
\]
The spectral bounds give
\[
\norm{e^{-tG^{1/2}}}\leq e^{-t\sqrt c},\qquad
\norm{e^{-tK^{1/2}}}\leq e^{-t\sqrt c}.
\]
These bounds follow from $G^{1/2},K^{1/2}\geq\sqrt c I$.
Hence,
\[
\Delta=\int_0^\infty e^{-tG^{1/2}}(G-K)e^{-tK^{1/2}}\,dt.
\]
Therefore,
\[
\norm{G^{1/2}-K^{1/2}}
\leq\left(\int_0^\infty e^{-2t\sqrt c}\,dt\right)\norm{G-K}
=\frac{1}{2\sqrt c}\norm{G-K}.
\]
The integral converges in operator norm. The identity
\[
G^{-1/2}-K^{-1/2}
=G^{-1/2}(K^{1/2}-G^{1/2})K^{-1/2}
\]
gives
\[
\norm{G^{-1/2}-K^{-1/2}}
\leq\frac{1}{2c^{3/2}}\norm{G-K}.
\]
This follows from $G,K\geq cI$.
Now,
\[
T_G-T_K=\Delta TG^{-1/2}+K^{1/2}T(G^{-1/2}-K^{-1/2}).
\]
Hence,
\[
\norm{T_G-T_K}
\leq\left(\frac{1}{2c}+\frac{\sqrt C}{2c^{3/2}}\right)
\norm{T}\norm{G-K}
=\Lambda_{c,C}\norm{T}\norm{G-K}.
\]
Here, we use $\norm{G^{-1/2}},\norm{K^{-1/2}}\leq c^{-1/2}$
and $\norm{K^{1/2}}\leq\sqrt C$.

We prove (ii). For $T_1,T_2\in\B(\mathcal H)$ and $\norm{x}=1$,
\[
\begin{aligned}
\left||\ip{T_1x}{x}|-|\ip{T_2x}{x}|\right|
&\leq|\ip{(T_1-T_2)x}{x}|
&& (\text{reverse triangle inequality})\\
&\leq\norm{T_1-T_2}
&& (\text{Cauchy--Schwarz}).
\end{aligned}
\]
Taking suprema in both directions gives
\[
|w(T_1)-w(T_2)|\leq\norm{T_1-T_2}.
\]
Apply this estimate to $T_G,T_K$ and use
\eqref{unitary-transfer}. This proves (ii).

We prove (iii). For every $x$ with $\norm{x}=1$,
\[
\begin{aligned}
|\ip{T_1x}{x}|
&\leq|\ip{T_2x}{x}|+\norm{T_1-T_2}
&& (\text{reverse triangle inequality and Cauchy--Schwarz}),\\
|\ip{T_2x}{x}|
&\leq|\ip{T_1x}{x}|+\norm{T_1-T_2}
&& (\text{the same estimate}).
\end{aligned}
\]
Taking infima gives
\[
\begin{aligned}
m(T_1)&\leq m(T_2)+\norm{T_1-T_2},\\
m(T_2)&\leq m(T_1)+\norm{T_1-T_2}.
\end{aligned}
\]
Thus, $|m(T_1)-m(T_2)|\leq\norm{T_1-T_2}$.
Apply this estimate to $T_G,T_K$ and use
\eqref{unitary-transfer}. This proves (iii).

Now, we prove (iv). The reverse triangle inequality for the operator
norm gives
\[
\left|\norm{T}_G-\norm{T}_K\right|
=\left|\norm{T_G}-\norm{T_K}\right|
\leq\norm{T_G-T_K}.
\]
The right-hand side tends to zero as $K\to G$ by the estimate
proved above. Hence, $G\mapsto\norm{T}_G$ is continuous.
\end{proof}

The next lemma is an $\alpha$-cut result for Zadeh's extension
principle~\cite{Zadeh1965}. Nguyen~\cite[Proposition~5.1]{Nguyen1978}
proved the corresponding result for continuous maps on fuzzy numbers.
We prove the version needed for $\Pcal$.
\begin{lemma}\label{general-cut}
Let $f:\Pcal\to\mathbb R$ be continuous and define
\[
\mu_f(r)=\sup\{\mu(G):f(G)=r\},
\]
where the supremum of the empty set is zero. Then, for every
$0<\alpha\leq1$,
\[
\{r\in\mathbb R:\mu_f(r)\geq\alpha\}
=f(\Gcal_\alpha).
\]
In particular, this set is a compact interval.
\end{lemma}
\begin{proof}
The inclusion from right to left follows from the definition
of $\mu_f$. For the reverse inclusion, let
$\mu_f(r)\geq\alpha$. Choose $G_n\in\Pcal$ such that
$f(G_n)=r$ and
\[
\lim_{n\to\infty}\mu(G_n)=\mu_f(r).
\]
For all sufficiently large $n$,
$\mu(G_n)\geq\alpha/2$. Compactness of
$\Gcal_{\alpha/2}$ gives a subsequence converging to some
$G\in\Gcal_{\alpha/2}$. Upper semicontinuity gives
\[
\mu(G)\geq\limsup_{n\to\infty}\mu(G_n)
=\mu_f(r)\geq\alpha.
\]
Hence, $G\in\Gcal_\alpha$. Continuity of $f$ gives
$f(G)=r$. This proves the reverse inclusion.

The set $f(\Gcal_\alpha)$ is compact because
$\Gcal_\alpha$ is compact. It is connected because
$\Gcal_\alpha$ is convex and $f$ is continuous. Every
compact connected subset of $\mathbb R$ is a compact
interval.
\end{proof}

The preceding lemmas give the interval description of the
fuzzy numerical-radius and Crawford-number cuts.
\begin{corollary}\label{fuzzy-radius-intervals}
Let $T\in\B(\mathcal H)$ and $0<\alpha\leq1$. Then
\begin{itemize}
\item[(i)]
\[
[\widetilde w(T)]_\alpha=[\ell_\alpha(T),u_\alpha(T)].
\]
\item[(ii)]
\[
[\widetilde m(T)]_\alpha=
\left[\inf_{G\in\Gcal_\alpha}m_G(T),
\sup_{G\in\Gcal_\alpha}m_G(T)\right].
\]
\end{itemize}
Both sets are compact intervals.
\end{corollary}
\begin{proof}
We prove (i). Define $f_w:\Pcal\to\mathbb R$ by
$f_w(G)=w_G(T)$. Lemma~\ref{continuity}(i) shows that $f_w$
is continuous. By the definition of $\mu_{\widetilde w(T)}$,
we have
\[
\mu_{\widetilde w(T)}(r)
=\sup\{\mu(G):f_w(G)=r\}.
\]
Therefore, Lemma~\ref{general-cut} gives
\[
\begin{aligned}
[\widetilde w(T)]_\alpha
&=\{r\in\mathbb R:\mu_{\widetilde w(T)}(r)\geq\alpha\}\\
&=f_w(\Gcal_\alpha)
=\{w_G(T):G\in\Gcal_\alpha\}.
\end{aligned}
\]
Since $\Gcal_\alpha$ is compact and $f_w$ is continuous,
$f_w(\Gcal_\alpha)$ is compact. Since $\Gcal_\alpha$ is convex,
it is connected; hence, its continuous image in $\mathbb R$ is
an interval. Thus, the minimum and maximum of $f_w$ on
$\Gcal_\alpha$ are attained, and
\[
\begin{aligned}
[\widetilde w(T)]_\alpha
&=\left[\min_{G\in\Gcal_\alpha}w_G(T),
\max_{G\in\Gcal_\alpha}w_G(T)\right]\\
&=[\ell_\alpha(T),u_\alpha(T)].
\end{aligned}
\]

We prove (ii). Define $f_m:\Pcal\to\mathbb R$ by
$f_m(G)=m_G(T)$. Lemma~\ref{continuity}(ii) shows that $f_m$
is continuous. By the definition of $\mu_{\widetilde m(T)}$,
\[
\mu_{\widetilde m(T)}(r)
=\sup\{\mu(G):f_m(G)=r\}.
\]
Hence, Lemma~\ref{general-cut} gives
\[
\begin{aligned}
[\widetilde m(T)]_\alpha
&=\{r\in\mathbb R:\mu_{\widetilde m(T)}(r)\geq\alpha\}\\
&=f_m(\Gcal_\alpha)
=\{m_G(T):G\in\Gcal_\alpha\}.
\end{aligned}
\]
As above, compactness and connectedness of $\Gcal_\alpha$ and
continuity of $f_m$ show that this image is a compact interval.
Its endpoints are the attained minimum and maximum of $f_m$ on
$\Gcal_\alpha$. Therefore,
\[
[\widetilde m(T)]_\alpha
=\left[\min_{G\in\Gcal_\alpha}m_G(T),
\max_{G\in\Gcal_\alpha}m_G(T)\right]
=\left[\inf_{G\in\Gcal_\alpha}m_G(T),
\sup_{G\in\Gcal_\alpha}m_G(T)\right].
\]
\end{proof}

The next corollary applies the fuzzy-number definition from the
Introduction to the two induced membership functions.
\begin{corollary}\label{fuzzy-number}
Let $T\in\B(\mathcal H)$. Then $\widetilde w(T)$ and
$\widetilde m(T)$ are fuzzy numbers.
\end{corollary}
\begin{proof}
Choose $G_0\in\Pcal$ with $\mu(G_0)=1$. Then
\[
\mu_{\widetilde w(T)}(w_{G_0}(T))
=\mu_{\widetilde m(T)}(m_{G_0}(T))=1.
\]
Therefore, both functions are normal. Let $\nu$ be either induced
membership function. By Corollary~\ref{fuzzy-radius-intervals},
all positive-level cuts of $\nu$ are intervals. Let
$r,s\in\mathbb R$ and put
$\alpha=\min\{\nu(r),\nu(s)\}$. If $\alpha=0$, then
fuzzy-convexity is immediate. If $\alpha>0$, then $r,s$ belong
to the $\alpha$-cut. Its convexity gives
\[
\nu(\lambda r+(1-\lambda)s)\geq\alpha
=\min\{\nu(r),\nu(s)\}
\]
for $0\leq\lambda\leq1$. Thus, $\nu$ is fuzzy-convex.

Each positive-level cut is also closed. To prove upper
semicontinuity, let $r_n\to r$. Suppose that
$\limsup_{n\to\infty}\nu(r_n)>\nu(r)$. Choose
$\alpha$ strictly between these two numbers. There is a subsequence
$(r_{n_k})$ such that $\nu(r_{n_k})\geq\alpha$ for every $k$.
Closedness of the $\alpha$-cut gives $r$ in that cut. Hence,
$\nu(r)\geq\alpha$, a contradiction. Thus, $\nu$ is upper
semicontinuous.

For every $G\in\Pcal$,
\[
0\leq m_G(T)\leq w_G(T)=w(T_G)
\leq\norm{T_G}
\leq\norm{G^{1/2}}\norm{T}\norm{G^{-1/2}}
\leq\sqrt{\frac Cc}\,\norm{T}.
\]
The last three inequalities follow from the standard bound
$w(T_G)\leq\norm{T_G}$, submultiplicativity, and
$cI\leq G\leq CI$. If $\nu(r)>0$, then its
defining supremum is positive. Thus,
some $G\in\Pcal$ satisfies $\mu(G)>0$ and $r=w_G(T)$ or
$r=m_G(T)$, according to the choice of $\nu$. Therefore,
\[
\operatorname{supp}\nu
=\overline{\{r:\nu(r)>0\}}
\subseteq[0,\sqrt{C/c}\,\norm{T}].
\]
The support is closed and bounded. Hence, it is compact.
\end{proof}

\subsection{Metric inequalities}
We use the standard comparison
\[
\frac12\norm{T}\leq w(T)\leq\norm{T},
\qquad T\in\B(\mathcal H).
\]
This is a basic numerical-radius inequality; see, for example,
Gustafson and Rao~\cite[Chapter~1]{GustafsonRao1997}.

The next theorem gives explicit distortion bounds in terms of
the uniform lower and upper metric bounds.
\begin{theorem}\label{metric-distortion}
Let $T\in\B(\mathcal H)$ and $G\in\Pcal$. Then
\begin{itemize}
\item[(i)]
\[
\frac12\sqrt{\frac cC}\,\norm{T}\leq w_G(T)\leq\sqrt{\frac Cc}\,\norm{T}.
\]
\item[(ii)] For every $0<\alpha\leq1$,
\[
\frac12\sqrt{\frac cC}\,\norm{T}
\leq\ell_\alpha(T)\leq u_\alpha(T)
\leq\sqrt{\frac Cc}\,\norm{T}.
\]
\end{itemize}
\end{theorem}
\begin{proof}
We prove (i). The metric bounds give
\[
\norm{T_G}\leq\norm{G^{1/2}}\norm{T}\norm{G^{-1/2}}
\leq\sqrt{\frac Cc}\norm{T}.
\]
The last inequality follows from $G\leq CI$ and $G\geq cI$.
Hence,
\[
w_G(T)=w(T_G)\leq\norm{T_G}
\leq\sqrt{\frac Cc}\norm{T}.
\]
For the lower bound,
\[
\norm{T}=\norm{G^{-1/2}T_GG^{1/2}}
\leq\sqrt{\frac Cc}\norm{T_G}
\leq2\sqrt{\frac Cc}\,w_G(T).
\]
Here, we use $\norm{T_G}\leq2w(T_G)$ and
$w(T_G)=w_G(T)$.
Thus, (i) holds.

We prove (ii). Taking the infimum and supremum over
$\Gcal_\alpha$ in the bounds of (i) gives
\[
\frac12\sqrt{\frac cC}\,\norm{T}
\leq\ell_\alpha(T)\leq u_\alpha(T)
\leq\sqrt{\frac Cc}\,\norm{T}.
\]
\end{proof}

\begin{samepage}
The next theorem transfers the two-sided inequality of
Abu-Omar and Kittaneh to each metric and to each fuzzy cut.
It uses the quantities $L_G$, $R_G$, $L_\alpha$, and $R_\alpha$
defined in the Introduction.

\begin{theorem}\label{AOK-fuzzy}
Let $T\in\B(\mathcal H)$ and $G\in\Pcal$. Then
\begin{itemize}
\item[(i)]
\[
L_G(T)\leq w_G(T)\leq R_G(T).
\]
\item[(ii)] For every $0<\alpha\leq1$,
\[
L_\alpha(T)\leq\ell_\alpha(T)
\leq u_\alpha(T)\leq R_\alpha(T).
\]
\end{itemize}
\end{theorem}
\end{samepage}
\begin{proof}
We prove (i). By unitary equivalence,
\[
|T_G|=U_G|T|_GU_G^{-1},\qquad
|T_G^*|=U_G|T^{\sharp_G}|_GU_G^{-1},\qquad
T_G^2=U_GT^2U_G^{-1}.
\]
Thus,
\[
\begin{aligned}
w(T_G)&=w_G(T),\\
m(T_G^2)&=m_G(T^2),\\
\norm{|T_G|^2+|T_G^*|^2}
&=\norm{|T|_G^2+|T^{\sharp_G}|_G^2}_G.
\end{aligned}
\]
Substitution in \eqref{classical-AOK} gives
$L_G(T)\leq w_G(T)\leq R_G(T)$. This proves (i).

We prove (ii). Taking the infimum of the left-hand inequality
and the supremum of the right-hand inequality in (i) over
$G\in\Gcal_\alpha$ gives
\[
L_\alpha(T)\leq\ell_\alpha(T)
\leq u_\alpha(T)\leq R_\alpha(T).
\]
\end{proof}

The next theorem transfers Kittaneh's modulus estimate to
each positive metric.
\begin{theorem}\label{kittaneh-modulus}
Let $T\in\B(\mathcal H)$ and $G\in\Pcal$. Then
\[
w_G(T)\leq\frac12
\norm{|T|_G+|T^{\sharp_G}|_G}_G.
\]
\end{theorem}
\begin{proof}
Unitary equivalence gives
\[
\begin{aligned}
w_G(T)&=w(T_G)\\
&\leq\frac12\norm{|T_G|+|T_G^*|}\\
&=\frac12\norm{|T|_G+|T^{\sharp_G}|_G}_G.
\end{aligned}
\]
The inequality follows from \eqref{classical-Kittaneh} and unitary
invariance.
\end{proof}

The next corollary also transfers the norm estimate of
Kittaneh to each metric and to each fuzzy cut.
\begin{corollary}
Let $T\in\B(\mathcal H)$, $G\in\Pcal$, and $0<\alpha\leq1$. Then
\begin{itemize}
\item[(i)]
\[
w_G(T)\leq\frac12\norm{T}_G+\frac12\norm{T^2}_G^{1/2}.
\]
\item[(ii)]
{\small
\[
u_\alpha(T)\leq\frac12\left(\sup_{G\in\Gcal_\alpha}\norm{T}_G+
\left(\sup_{G\in\Gcal_\alpha}\norm{T^2}_G\right)^{1/2}\right).
\]}
\end{itemize}
\end{corollary}
\begin{proof}
We prove (i). By the second inequality in
\eqref{classical-Kittaneh} and unitary transfer, for every
$G\in\Pcal$,
\[
w_G(T)\leq\frac12\norm{T}_G+\frac12\norm{T^2}_G^{1/2}.
\]

We prove (ii). Taking the supremum over
$G\in\Gcal_\alpha$ in (i) gives
\[
u_\alpha(T)\leq\frac12\sup_{G\in\Gcal_\alpha}\norm{T}_G
+\frac12\left(\sup_{G\in\Gcal_\alpha}\norm{T^2}_G\right)^{1/2}.
\]
\end{proof}

The next example gives a nonconstant fuzzy numerical-radius
cut and equality in the two-sided inequality
\eqref{classical-AOK}.
\begin{example}
Let $\mathcal H=\mathbb C^2$, $c=1$, $C=2$, and
\[
G_s=\begin{pmatrix}1&0\\0&s\end{pmatrix},
\qquad 1\leq s\leq2.
\]
Let $\mathcal S=\{G_s:1\leq s\leq2\}$ and define
\[
\mu(G)=
\begin{cases}
2-s,&G=G_s\text{ for some }s\in[1,2],\\
0,&G\notin\mathcal S.
\end{cases}
\]
The set $\mathcal S$ is compact, and $s\mapsto\mu(G_s)=2-s$
is continuous on $[1,2]$. We check upper semicontinuity at
all points, including the endpoints. Let $G_n\to G$ in
$\Pcal$. If $G\notin\mathcal S$, closedness of $\mathcal S$
shows that $G_n\notin\mathcal S$ for all sufficiently large
$n$. Hence, $\mu(G_n)\to0=\mu(G)$. If $G=G_s\in\mathcal S$,
for indices with $G_n\in\mathcal S$, write $G_n=G_{s_n}$.
Then $s_n\to s$ and $\mu(G_n)=2-s_n\to2-s$. For all
other indices, $\mu(G_n)=0$. Thus,
$\limsup_{n\to\infty}\mu(G_n)\leq2-s=\mu(G)$.
This argument also covers $s=1$ and $s=2$. Hence, $\mu$ is
upper semicontinuous on $\Pcal$. Also, $\mu(G_1)=1$ and
\[
\Gcal_\alpha=\{G_s:1\leq s\leq2-\alpha\}
\qquad(0<\alpha\leq1),
\]
which is nonempty, compact and convex.

For
\[
T=\begin{pmatrix}0&0\\1&0\end{pmatrix},
\]
we have
\[
T_{G_s}=\begin{pmatrix}0&0\\\sqrt{s}&0\end{pmatrix},
\qquad T_{G_s}^2=\zeroop,
\qquad w_{G_s}(T)=\frac{\sqrt{s}}2.
\]
Consequently,
\[
[\widetilde w(T)]_\alpha
=\left[\frac12,\frac{\sqrt{2-\alpha}}2\right].
\]
Also,
\[
|T_{G_s}|^2+|T_{G_s}^*|^2=sI.
\]
Since $m(\zeroop)=w(\zeroop)=0$, both bounds in
\eqref{classical-AOK} are equalities for every $s\in[1,2]$.
For the fixed block operator
\[
\mathcal T=\begin{pmatrix}\zeroop&T\\T&\zeroop\end{pmatrix},
\]
put
\[
\mathcal U=\frac1{\sqrt2}
\begin{pmatrix}I&I\\I&-I\end{pmatrix}.
\]
Since $\mathcal U^* = \mathcal U$, $\mathcal U^2=I$, and
$\mathcal U$ commutes with $\widehat G_s=G_s\oplus G_s$,
$\mathcal U$ is unitary on this direct-sum metric. Moreover,
\[
\mathcal U^*\mathcal T\mathcal U
=\begin{pmatrix}T&\zeroop\\\zeroop&-T\end{pmatrix}.
\]
For $x,y\in\mathcal H$ with
$\norm{x}_{G_s}^2+\norm{y}_{G_s}^2=1$, we have
\[
\begin{aligned}
|\ip{Tx}{x}_{G_s}-\ip{Ty}{y}_{G_s}|
&\leq |\ip{Tx}{x}_{G_s}|+|\ip{Ty}{y}_{G_s}|\\
&\leq w_{G_s}(T)
  \big(\norm{x}_{G_s}^2+\norm{y}_{G_s}^2\big)\\
&=w_{G_s}(T).
\end{aligned}
\]
Taking $y=0$ also gives the reverse inequality for the numerical
radius. Therefore,
\[
\begin{aligned}
w_{\widehat G_s}(\mathcal T)
&=w_{\widehat G_s}(\mathcal U^*\mathcal T\mathcal U)\\
&=w_{\widehat G_s}
  \begin{pmatrix}T&\zeroop\\\zeroop&-T\end{pmatrix}\\
&=w_{G_s}(T)=\frac{\sqrt{s}}2.
\end{aligned}
\]
Thus, the off-diagonal bounds are also equalities for every $s$.
\end{example}

\subsection{Block operators}
\begin{samepage}
The next lemma records four known block-numerical-radius identities
from Hirzallah, Kittaneh, and Shebrawi~\cite[Lemma 2.1]
{HirzallahKittanehShebrawi2011}. Their metric forms follow by
unitary equivalence and are stated here for later use.
\begin{lemma}\label{block-identities}
Let $T_1,T_2\in\B(\mathcal H)$, $G\in\Pcal$, and
$\theta\in\mathbb R$. Then
\begin{itemize}
\item[(i)]
\[
w_{\widehat G}\begin{pmatrix}T_1&\zeroop\\\zeroop&T_2\end{pmatrix}
=\max\{w_G(T_1),w_G(T_2)\}.
\]
\item[(ii)]
\[
w_{\widehat G}\begin{pmatrix}\zeroop&T_1\\e^{i\theta}T_2&\zeroop\end{pmatrix}
=w_{\widehat G}\begin{pmatrix}\zeroop&T_1\\T_2&\zeroop\end{pmatrix}.
\]
\item[(iii)]
\[
w_{\widehat G}\begin{pmatrix}\zeroop&T_1\\T_2&\zeroop\end{pmatrix}
=w_{\widehat G}\begin{pmatrix}\zeroop&T_2\\T_1&\zeroop\end{pmatrix}.
\]
\item[(iv)]
\[
w_{\widehat G}\begin{pmatrix}T_1&T_2\\T_2&T_1\end{pmatrix}
=\max\{w_G(T_1+T_2),w_G(T_1-T_2)\}.
\]
\end{itemize}
\end{lemma}
\end{samepage}

The next theorem transfers the two-sided block inequality of
Hirzallah, Kittaneh and Shebrawi to each positive metric.
\begin{theorem}\label{block-main}
Let $T_1,T_2,T_3,T_4\in\B(\mathcal H)$ and $G\in\Pcal$. Then
\[
\begin{aligned}
\max\left\{w_G(T_1),w_G(T_4),
\frac{w_G(T_2+T_3)}2,\frac{w_G(T_2-T_3)}2\right\}
&\leq w_{\widehat G}
\begin{pmatrix}T_1&T_2\\T_3&T_4\end{pmatrix}\\
&\leq\max\{w_G(T_1),w_G(T_4)\}\\
&\quad+\frac{w_G(T_2+T_3)+w_G(T_2-T_3)}2.
\end{aligned}
\]
\end{theorem}
\begin{proof}
The operator
\[
U_{\widehat G}=\begin{pmatrix}G^{1/2}&\zeroop\\
\zeroop&G^{1/2}\end{pmatrix}
\]
is unitary from $(\mathcal H\oplus \mathcal H,\langle\cdot,\cdot\rangle_{\widehat G})$
onto $\mathcal H\oplus \mathcal H$. It maps the block operator to
\[
\begin{pmatrix}(T_1)_G&(T_2)_G\\
(T_3)_G&(T_4)_G\end{pmatrix}.
\]
Apply \eqref{classical-block} and use
\[
w((T_j)_G)=w_G(T_j),\qquad
w((T_2)_G\pm(T_3)_G)=w_G(T_2\pm T_3).
\]
These identities follow from \eqref{unitary-transfer}.
\end{proof}

\begin{samepage}
The next corollary gives fuzzy-cut bounds for a general
$2\times2$ block operator. It uses $a_G$ and $b_G$ from the
Introduction.
\begin{corollary}\label{fuzzy-block}
Let $0<\alpha\leq1$ and
\[
\mathcal T=\begin{pmatrix}T_1&T_2\\T_3&T_4\end{pmatrix},
\qquad T_1,T_2,T_3,T_4\in\B(\mathcal H).
\]
Then
\begin{itemize}
\item[(i)]
\[
\begin{aligned}
\inf_{G\in\Gcal_\alpha}a_G(\mathcal T)
&\leq\inf_{G\in\Gcal_\alpha}w_{\widehat G}(\mathcal T)\\
&\leq\sup_{G\in\Gcal_\alpha}w_{\widehat G}(\mathcal T)\\
&\leq\sup_{G\in\Gcal_\alpha}b_G(\mathcal T).
\end{aligned}
\]
\item[(ii)]
\[
\begin{aligned}
[\widetilde w_2(\mathcal T)]_\alpha
&=\left[\inf_{G\in\Gcal_\alpha}w_{\widehat G}(\mathcal T),
\sup_{G\in\Gcal_\alpha}w_{\widehat G}(\mathcal T)\right]\\
&\subseteq\left[\inf_{G\in\Gcal_\alpha}a_G(\mathcal T),
\sup_{G\in\Gcal_\alpha}b_G(\mathcal T)\right].
\end{aligned}
\]
\end{itemize}
\end{corollary}
\end{samepage}
\begin{proof}
We prove (i). Theorem~\ref{block-main} gives
\[
a_G(\mathcal T)\leq w_{\widehat G}(\mathcal T)
\leq b_G(\mathcal T)
\qquad(G\in\Pcal).
\]
Taking infima and suprema gives the first chain.

We prove (ii). The proof of Lemma~\ref{continuity} applies on
$\mathcal H\oplus\mathcal H$, since
$cI\leq\widehat G,\widehat K\leq CI$. Moreover,
\[
\norm{\widehat G-\widehat K}=\norm{G-K}.
\]
Thus, the map $G\mapsto w_{\widehat G}(\mathcal T)$ is continuous.
Lemma~\ref{general-cut} gives the equality with the interval
of its minimum and maximum. The first chain gives the stated
interval inclusion.
\end{proof}

The next corollary specializes the block estimate to
off-diagonal operators and records the corresponding
fuzzy-cut bounds.
\begin{corollary}\label{off-diagonal}
Let $T_1,T_2\in\B(\mathcal H)$, $G\in\Pcal$, and $0<\alpha\leq1$. Then
\begin{itemize}
\item[(i)]
\[
\begin{aligned}
\frac12\max\{w_G(T_1+T_2),w_G(T_1-T_2)\}
&\leq w_{\widehat G}
\begin{pmatrix}\zeroop&T_1\\T_2&\zeroop\end{pmatrix}\\
&\leq\frac12\big(w_G(T_1+T_2)+w_G(T_1-T_2)\big).
\end{aligned}
\]
\item[(ii)]
\[
\begin{aligned}
&\frac12\inf_{G\in\Gcal_\alpha}
\max\{w_G(T_1+T_2),w_G(T_1-T_2)\}\\
&\quad\leq\inf_{G\in\Gcal_\alpha}
 w_{\widehat G}\begin{pmatrix}\zeroop&T_1\\T_2&\zeroop\end{pmatrix}\\
&\quad\leq\sup_{G\in\Gcal_\alpha}
 w_{\widehat G}\begin{pmatrix}\zeroop&T_1\\T_2&\zeroop\end{pmatrix}\\
&\quad\leq\frac12\sup_{G\in\Gcal_\alpha}
 \big(w_G(T_1+T_2)+w_G(T_1-T_2)\big).
\end{aligned}
\]
\end{itemize}
\end{corollary}
\begin{proof}
We prove (i). Apply Theorem~\ref{block-main} to the block
operator
\[
\mathcal T=\begin{pmatrix}\zeroop&T_1\\T_2&\zeroop\end{pmatrix}.
\]
Its diagonal blocks are zero, and its off-diagonal blocks are
$T_1$ and $T_2$. Theorem~\ref{block-main} gives the pointwise
inequalities in (i).

We prove (ii). Taking the infimum in the lower bound of (i)
and the supremum in its upper bound gives the fuzzy-cut
inequalities.
\end{proof}

The next example shows that both off-diagonal estimates can
be attained at the same time.
\begin{example}
Let $T\in\B(\mathcal H)$ and $G\in\Pcal$. Put
\[
\mathcal T=\begin{pmatrix}\zeroop&T\\T&\zeroop\end{pmatrix}.
\]
Lemma~\ref{block-identities} gives
\[
w_{\widehat G}(\mathcal T)=w_G(T).
\]
The lower and upper bounds in Corollary~\ref{off-diagonal}
both equal $w_G(T)$.
\end{example}

The next corollary gives an exact value for an
antisymmetric off-diagonal block.
\begin{corollary}
Let $T\in\B(\mathcal H)$ and $G\in\Pcal$. Then
\begin{itemize}
\item[(i)]
\[
w_{\widehat G}\begin{pmatrix}\zeroop&T\\-T&\zeroop\end{pmatrix}
=w_G(T).
\]
\item[(ii)] Both bounds in part (i) of Corollary~\ref{off-diagonal}
are equalities
for this choice of blocks.
\end{itemize}
\end{corollary}
\begin{proof}
We prove (i). By the phase identity in
Lemma~\ref{block-identities},
\[
\begin{aligned}
w_{\widehat G}\begin{pmatrix}\zeroop&T\\-T&\zeroop\end{pmatrix}
&=w_{\widehat G}\begin{pmatrix}\zeroop&T\\T&\zeroop\end{pmatrix}\\
&=w_G(T).
\end{aligned}
\]

We prove (ii). Since $w_G(-T)=w_G(T)$,
\[
\frac12\max\{w_G(T-T),w_G(T+T)\}=w_G(T)
\]
and
\[
\frac12\big(w_G(T-T)+w_G(T+T)\big)=w_G(T).
\]
Thus, both bounds in Corollary~\ref{off-diagonal} are equalities.
\end{proof}

The next example gives equality in the upper bound of the
metric block inequality.
\begin{example}
Let $a,b>0$ and $G\in\Pcal$. Put
\[
T_1=T_4=aI,\qquad T_2=T_3=bI.
\]
The block unitary
\[
U_2=\frac1{\sqrt2}
\begin{pmatrix}I&I\\I&-I\end{pmatrix}
\]
commutes with $\widehat G$ and satisfies
\[
U_2^*\begin{pmatrix}aI&bI\\bI&aI\end{pmatrix}U_2
=\begin{pmatrix}(a+b)I&\zeroop\\
\zeroop&(a-b)I\end{pmatrix}.
\]
Consequently,
\[
w_{\widehat G}\begin{pmatrix}aI&bI\\bI&aI\end{pmatrix}
=\max\{|a+b|,|a-b|\}=a+b.
\]
The upper bound in Theorem~\ref{block-main} is also
\[
a+\frac{2b+0}{2}=a+b.
\]
Thus, the upper bound is attained.
\end{example}

\subsection{Finite-dimensional bounds}
Assume throughout this section that $\mathcal H=\mathbb C^n$.
The next lemma records the Rayleigh--Ritz formula and the
Weyl perturbation estimate for the largest eigenvalue; both are
standard (see Horn and Johnson~
\cite[Chapters~4 and~6]{HornJohnson2013}).
\begin{lemma}\label{rayleigh}
Let $T_1,T_2\in M_n(\mathbb C)$ be Hermitian. Then
\begin{itemize}
\item[(i)]
\[
\lambda_{\max}(T_1)=\max_{\norm{x}=1}\ip{T_1x}{x}.
\]
\item[(ii)]
\[
|\lambda_{\max}(T_1)-\lambda_{\max}(T_2)|
\leq\norm{T_1-T_2}.
\]
\end{itemize}
\end{lemma}

The next lemma is the standard Hermitian support-function
representation of the numerical radius; see Gustafson and Rao~
\cite[Chapter~1]{GustafsonRao1997}.
\begin{lemma}\label{hermitian-representation}
Let $T\in M_n(\mathbb C)$. Then
\[
w(T)=\max_{\theta\in[0,2\pi]}
\lambda_{\max}(H_T(\theta)).
\]
\end{lemma}

The next theorem gives an explicit error bound for the
angular discretization $w_N(T)$.
\begin{theorem}\label{angular-error}
Let $T\in M_n(\mathbb C)$ and $N\geq1$. Then
\[
0\leq w(T)-w_N(T)\leq\frac{\pi}{N}\norm{T}.
\]
\end{theorem}
\begin{proof}
The grid is contained in $[0,2\pi]$. Thus,
$w_N(T)\leq w(T)$. Moreover,
\[
\begin{aligned}
\norm{H_T(\theta)-H_T(\phi)}
&=\norm{\Re\big((e^{i\theta}-e^{i\phi})T\big)}\\
&\leq|e^{i\theta}-e^{i\phi}|\norm{T}\\
&\leq|\theta-\phi|\norm{T}.
\end{aligned}
\]
Here, we use $\|\Re R\|\leq\|R\|$ for each bounded operator $R$,
and $|e^{iu}-e^{iv}|\leq|u-v|$.
Let $\theta_*$ be a maximizing angle in
Lemma~\ref{hermitian-representation}. Choose a grid point $\theta_k=2\pi k/N$ and a
representative $\widetilde\theta_k=\theta_k+2\pi m$,
$m\in\mathbb Z$, such that
$|\theta_*-\widetilde\theta_k|\leq\pi/N$.
Since $H_T$ is $2\pi$-periodic,
$H_T(\widetilde\theta_k)=H_T(\theta_k)$. Lemma~\ref{rayleigh}
gives
\[
w(T)-w_N(T)
\leq\lambda_{\max}(H_T(\theta_*))-
\lambda_{\max}(H_T(\theta_k))
\leq\norm{H_T(\theta_*)-H_T(\widetilde\theta_k)}
\leq\frac{\pi}{N}\norm{T}.
\]
The last estimate follows from the choice of $\theta_k$, periodicity,
and Lemma~\ref{rayleigh}.
This proves the upper error bound.
\end{proof}

\begin{samepage}
The next theorem combines the angular error, the metric perturbation
estimate, and the eigenvalue errors to give explicit endpoint
enclosures.
\begin{theorem}\label{conditional-endpoints}
Let $\Gcal_\alpha\subseteq\Pcal\subseteq M_n(\mathbb C)$ be a
nonempty compact cut, and let
\[
\mathcal N_\alpha=\{G_1,\ldots,G_M\}\subseteq\Gcal_\alpha
\]
be a $\delta$-net in the operator norm. Assume that the net property
is certified and that $\tau\geq\norm{T}$ is a certified upper
bound. Let $N\geq1$ and $\eta\geq0$. For each $j$, put
\[
q_j=w_N(T_{G_j}).
\]
Suppose that a validated computation gives a value $\widehat q_j$
with $|\widehat q_j-q_j|\leq\eta$. The error bound $\eta$
must include all errors in forming $T_{G_j}$, evaluating the angular
grid, and computing the largest eigenvalue, including floating-point
and eigensolver errors. All numerical bounds in the conclusion must
be evaluated with outward rounding.
Set
\[
d_N=\frac{\pi}{N}\sqrt{\frac Cc}\,\tau,
\qquad
e_\delta=\Lambda_{c,C}\tau\delta.
\]
Then
\begin{itemize}
\item[(i)]
\[
\min_j\widehat q_j-e_\delta-\eta
\leq\ell_\alpha(T)
\leq\min_j\widehat q_j+d_N+\eta.
\]
\item[(ii)]
\[
\max_j\widehat q_j-\eta
\leq u_\alpha(T)
\leq\max_j\widehat q_j+d_N+e_\delta+\eta.
\]
\end{itemize}
\end{theorem}
\end{samepage}
\begin{proof}
We prove (i). Theorem~\ref{angular-error} and the metric
bounds give
\[
q_j\leq w_{G_j}(T)\leq q_j+d_N
\qquad(1\leq j\leq M).
\]
Also,
\[
\widehat q_j-\eta\leq q_j\leq\widehat q_j+\eta.
\]
Since the net is contained in $\Gcal_\alpha$,
\[
\begin{aligned}
\ell_\alpha(T)
&\leq\min_j w_{G_j}(T)\\
&\leq\min_j\widehat q_j+d_N+\eta.
\end{aligned}
\]
For each $G\in\Gcal_\alpha$, choose $G_j$ such that
$\norm{G-G_j}\leq\delta$. Lemma~\ref{continuity}
gives
\[
\begin{aligned}
w_G(T)&\geq w_{G_j}(T)-e_\delta\\
&\geq q_j-e_\delta\\
&\geq\widehat q_j-e_\delta-\eta\\
&\geq\min_i\widehat q_i-e_\delta-\eta.
\end{aligned}
\]
Taking the infimum over $G$ proves the lower bound in (i).
Thus, both bounds in (i) hold.

We prove (ii). Since the net is contained in $\Gcal_\alpha$,
\[
u_\alpha(T)
\geq\max_jw_{G_j}(T)
\geq\max_j\widehat q_j-\eta.
\]
For arbitrary $G\in\Gcal_\alpha$ and its net point $G_j$,
\[
\begin{aligned}
w_G(T)&\leq w_{G_j}(T)+e_\delta\\
&\leq q_j+d_N+e_\delta\\
&\leq\widehat q_j+d_N+e_\delta+\eta\\
&\leq\max_i\widehat q_i+d_N+e_\delta+\eta.
\end{aligned}
\]
Taking the supremum over $G$ proves the upper bound in (ii).
\end{proof}

\begin{remark}
The term $d_N$ measures the error from angular discretization, and
$e_\delta$ measures the error from metric-net approximation. The
bound $\eta$ accounts for the total error in each computed
angular-grid value. A finer angular grid and a finer metric net
reduce the corresponding error terms.
\end{remark}

\subsubsection{Numerical illustration}
The following example illustrates the sizes of the angular-discretization
and metric-net terms in Theorem~\ref{conditional-endpoints} for a
one-parameter family of metrics. The computations use ordinary
double-precision arithmetic. They are included to illustrate the numerical
expressions and are not presented as validated endpoint enclosures.
The accompanying file
\texttt{fuzzy\_numerical\_radius.py} reproduces the computations.

\begin{example}
Let
\[
T=\begin{pmatrix}
1+0.2i&1.3-0.7i\\
-0.4+0.5i&-0.6+0.1i
\end{pmatrix},
\qquad
G_s=\begin{pmatrix}1&0\\0&s\end{pmatrix},
\quad 1\leq s\leq2.
\]
Here $c=1$ and $C=2$. Define $\mu(G_s)=1$ for
$1\leq s\leq2$ and set $\mu(G)=0$ outside this segment.
Thus, $\mu$ is the indicator of a closed set. Hence, it is upper
semicontinuous. Every positive-level cut is the full segment.
Take the uniform mesh
$s_j=1+0.01j$, $j=0,1,\ldots,100$. It includes both
endpoints $1$ and $2$. Every $s\in[1,2]$ is within $0.005$
of a mesh point, and
\[
\norm{G_s-G_t}=|s-t|.
\]
Therefore, this mesh is a certified $\delta$-net with
$\delta=0.005$.
A direct calculation gives
\[
T^*T=\begin{pmatrix}
29/20&29/20-7i/10\\
29/20+7i/10&51/20
\end{pmatrix}
\]
and
\[
\norm{T}^2=2+\frac{\sqrt{1158}}{20}
<\frac{7403}{2000}
<\left(\frac{77}{40}\right)^2.
\]
The first comparison follows from $1158<(3403/100)^2$. The second
follows from $7403\cdot1600<5929\cdot2000$. Thus, we may take
the certified norm bound $\tau=77/40=1.925$. The error terms are
\[
d_N=\frac{77\pi\sqrt2}{40N},
\qquad
e_\delta=\left(\frac12+\frac{\sqrt2}{2}\right)
\frac{77}{40}(0.005).
\]
For the table, we evaluate the algebraic endpoint expressions with
$\eta=0$ in order to display the effects of $d_N$ and $e_\delta$
separately. This choice is only a nominal substitution: the computed
values are obtained in ordinary double precision, and the accompanying
script does not provide a validated error bound for them. Thus, the table
is illustrative and does not assert certified enclosures for
$\ell_\alpha(T)$ or $u_\alpha(T)$. A certified application of
Theorem~\ref{conditional-endpoints} requires a rigorously justified
value of $\eta$ and outward-rounded evaluation, as specified in the
theorem.

For each $N$, let $q_{\min}$ and $q_{\max}$ denote the minimum
and maximum of the computed values $w_N(T_{G_{s_j}})$ over the
metric mesh. The displayed values are rounded to six decimal places.

The repeated values are expected: the mesh minimum and maximum occur
at $s=2$ and $s=1$, respectively. The maximizing angular grid point
is $\theta=29\pi/16$, which belongs to both angular grids. The
angular-discretization term decreases as $N$ increases. The metric-net
term remains unchanged because the same metric net is used in both rows.

\begin{table}[htbp]
\centering
\small
\caption{Illustrative double-precision values of the endpoint expressions
with the nominal substitution $\eta=0$. In the last two columns, each
ordered pair gives the lower and upper endpoint expressions, respectively,
for the indicated quantity.}
\begin{tabular}{c|c|c|c|c}
$N$ & $q_{\min}$ & $q_{\max}$
& \shortstack{Pair for $\ell_\alpha(T)$\\(lower, upper)}
& \shortstack{Pair for $u_\alpha(T)$\\(lower, upper)} \\ \hline
$128$ & $1.413572$ & $1.484442$
& $(1.401953,1.480388)$ & $(1.484442,1.562877)$ \\
$256$ & $1.413572$ & $1.484442$
& $(1.401953,1.446980)$ & $(1.484442,1.529469)$ \\
\end{tabular}
\end{table}
\end{example}

\section*{Declarations}
\begin{itemize}
\item \textbf{Author contributions.}
Wasim Audeh and Hamid Reza Moradi identified the research problem and
developed the main mathematical ideas. They carried out the mathematical
investigations and wrote the theoretical parts of the manuscript. Mona
Moradi developed the fuzzy-set framework used in the paper. She formulated
the approach for extending the operator inequalities to the fuzzy setting.
She also developed the Python code and performed the numerical experiments.
\item \textbf{Conflict of interest.}
The authors declare that they have no conflict of interest.
\item \textbf{Funding.}
The authors received no funding for this work.
\item \textbf{Data availability.}
No datasets were generated or analysed during the current study.
\item \textbf{Code availability.}
The Python source file
\texttt{fuzzy\_numerical\_radius.py}, which reproduces the
numerical computations in the illustration, is provided as supplementary
material.
\end{itemize}

\end{document}